\documentclass[11pt,a4paper,twoside]{article}
\usepackage[T1]{fontenc}
\usepackage{amsmath,amssymb,amsthm,mathtools}
\usepackage{newtxtext,newtxmath,microtype}
\usepackage[hcentering,width=157mm,top=26mm,bottom=26mm,headheight=15pt,headsep=9mm]{geometry}
\usepackage{booktabs,enumitem,fancyhdr,titlesec}
\titlespacing*{\section}{0pt}{2.3ex plus .6ex minus .2ex}{1.2ex}
\titlespacing*{\subsection}{0pt}{1.9ex plus .4ex minus .1ex}{.9ex}
\usepackage{xcolor,tikz}
\usepackage{array}
\usepackage{caption}
\definecolor{ink}{HTML}{153D54}
\definecolor{accent}{HTML}{A34427}
\newcommand{\Sp}{\mathcal S}
\newcommand{\Ex}{\mathcal E}
\newcommand{\Fl}{\mathcal F}
\newcommand{\Sy}{\operatorname{Sym}}
\newcommand{\si}{\operatorname{si}}
\newcommand{\spn}[1]{\langle #1\rangle}
\definecolor{link}{HTML}{115E61}
\usepackage[unicode,hyperfootnotes=false,bookmarksnumbered,colorlinks,allcolors=link]{hyperref}
\hypersetup{pdftitle={A Negative Answer to Mason's Question on Matroid Products and Powers},
  pdfauthor={Zihao Huang, Miao Wang and Suijie Wang},
  pdfsubject={Nonexistence of freest matroid products and powers},
  pdfkeywords={matroid, tensor product, symmetric power, exterior power, weak order}}
\usepackage[nameinlink,noabbrev]{cleveref}
\setlist[enumerate]{label=\textup{(\roman*)},leftmargin=*,itemsep=2pt,topsep=4pt}
\numberwithin{equation}{section}
\newtheorem{theorem}{Theorem}[section]
\newtheorem{question}{Question}
\newtheorem{lemma}[theorem]{Lemma}
\newtheorem{proposition}[theorem]{Proposition}
\newtheorem{corollary}[theorem]{Corollary}
\theoremstyle{remark}
\newtheorem*{remark}{Remark}
\crefname{theorem}{Theorem}{Theorems}
\crefname{question}{Question}{Questions}
\crefname{lemma}{Lemma}{Lemmas}
\crefname{proposition}{Proposition}{Propositions}
\crefname{corollary}{Corollary}{Corollaries}
\crefname{figure}{Figure}{Figures}
\crefname{section}{Section}{Sections}
\crefname{subsection}{Section}{Sections}
\crefname{equation}{Equation}{Equations}
\newcommand{\statementanchor}{\ifvmode\allowbreak\fi\leavevmode\phantomsection}
\newcommand{\cl}{\operatorname{cl}}
\newcommand{\wk}{\leq_{\mathrm w}}
\newcommand{\ten}{\mathcal T}

\begin{document}
\thispagestyle{plain}
\begin{center}
  {\Large\bfseries A Negative Answer to Mason's Question\\[3pt]
  on Matroid Products and Powers\par}
  \vspace{9pt}
  {\large Zihao Huang,\enspace Miao Wang\enspace and\enspace Sui{}jie Wang\par}
\end{center}
\begingroup
\makeatletter
\long\def\@makefntext#1{\parindent=0pt\relax\raggedright\noindent#1}
\makeatother
\renewcommand{\thefootnote}{}
\footnotetext{\textit{2020 Mathematics Subject Classification.} Primary 05B35. Secondary 05B25, 51E20.\par
\textit{Key words and phrases.} Tensor product, symmetric power, exterior power, weak order.}
\endgroup

\begin{list}{}{\setlength{\leftmargin}{1.5em}\setlength{\rightmargin}{1.5em}}
\item\relax\small
\textsc{Abstract.}
For every pair of integers $r\ge14$ and $q\ge1$, we construct a
simple $3$-connected matroid $M$ of rank $r$ on $56q+r-2$ points,
representable over every infinite field. The poset of full-rank
tensor products of $U_{2,3}$ and $M$ under the weak order has at
least $2^q$ connected components. The same lower bound holds
for the full-rank symmetric powers of $M$ in each degree $d\ge2$
and for its exterior powers satisfying Mason's axioms E1 and E2 in
each degree $2\le k\le r-2$. For fixed $r$, these simultaneous
lower bounds are exponential in the number of points of $M$.
Since each family is nonempty and has no greatest element, this
answers three forms of Mason's freest-member question in the negative.
\end{list}

\section{Introduction}\label{sec:intro}

In 1981, Mason \cite[pp.~519--520]{Mason} asked whether matroid
products and powers admit a \emph{freest member}, one whose
independent sets include those of every other member of the family.

All matroids are finite. Write $E(M)$, $r_M$ and $r(M)$ for the
ground set, rank function and rank of $M$, respectively, and
$U_{a,b}$ for the uniform matroid of rank $a$ on $b$ elements.
For matroids $P,Q$ on the same labeled set $E$, write $P\wk Q$ if
$r_P(X)\le r_Q(X)$ for all $X\subseteq E$. Equivalently, every
independent set of $P$ is independent in $Q$. A freest member is
therefore a greatest element in this \emph{weak order}. In a finite
poset every element lies below some maximal element, so a unique
maximal element is greatest.

We allow nonrepresentable products and powers. \Cref{sec:basics}
gives the defining axioms and the constructions induced by linear
representations.

\begin{question}\label{q:tensor}
If matroids $A$ and $B$ admit a tensor product of rank $r(A)r(B)$,
must the poset $\ten(A,B)$ of all such products have a greatest element?
\end{question}

\begin{question}\label{q:symmetric}
Let $d\ge2$ be an integer. If a matroid $M$ admits a $d$th symmetric
power of rank $\binom{r(M)+d-1}{d}$, must the poset $\Sp_d(M)$ of
all such powers have a greatest element?
\end{question}

\begin{question}\label{q:exterior}
Let $M$ be a matroid and let $2\le k\le r(M)$ be an integer.
If $M$ admits a $k$th exterior power satisfying Mason's axioms E1
and E2, must the poset $\Ex_k(M)$ of all such powers have a greatest
element?
\end{question}

A \emph{component} of a poset is a connected component of its
undirected Hasse diagram. In a finite poset, every comparable pair
is joined by a chain of covers. Thus two elements with a common
upper bound lie in the same component.

The weak orders of matroid products and powers can be highly
disconnected, even for a single $3$-connected matroid representable
over every infinite field.

\begin{samepage}
\begin{theorem}\statementanchor\label{thm:mason}%
For every integer $r\ge14$, there is a simple $3$-connected matroid
$M$ of rank $r$ on $r+54$ points, representable over every infinite
field, such that each of the following posets has at least two
connected components and hence no greatest element:
\begin{enumerate}
\item $\ten(U_{2,3},M)$;
\item $\Sp_d(M)$ for every integer $d\ge2$;
\item $\Ex_k(M)$ for every integer $2\le k\le r-2$.
\end{enumerate}
For each infinite field $K$, there are two $K$-representations of
$M$ whose induced matroids lie in distinct components of each
poset above. In \textup{(i)} both products use the same
$K$-representation of $U_{2,3}$.
\end{theorem}
\end{samepage}

\Cref{thm:mason} answers all three questions in the negative.
The absence of a greatest element alone does not imply
disconnectedness. For example, adjoining a least element to an
antichain of size $s\ge2$ gives a connected poset with $s$ maximal
elements.

Write $c(\mathcal P)$ for the number of components of a finite
poset $\mathcal P$. Fix integers $r\ge14$ and $N\ge r+54$, and put
$q=\lfloor(N-r+2)/56\rfloor$. Since $q\ge1$ and $N\ge56q+r-2$,
\cref{prop:many} gives a simple $3$-connected matroid $M$ of rank
$r$ on $N$ points such that
\[
 \min\bigl\{c(\ten(U_{2,3},M)),\,c(\Sp_d(M)),\,c(\Ex_k(M))\bigr\}
 \ \ge\ 2^q
\]
for every $d\ge2$ and $2\le k\le r-2$. For each infinite field
$K$, one can choose $2^q$ representations of $M$ over $K$ so that,
in each of these posets, the induced matroids lie in pairwise
distinct components. For fixed $r$, the bound is exponential in $N$.
To our knowledge, this is the first construction in which a single
simple $3$-connected matroid provides counterexamples to all three
questions.

Fix one of these posets $\mathcal P$. For $1\le i\le q$, we
associate to each $P\in\mathcal P$ a rank-three minor $D_i(P)$ on
nine fixed labels. The restrictions and contractions are independent
of $P$, and at each contraction the set contracted has the same rank
for all $P\in\mathcal P$. Hence each map $P\mapsto D_i(P)$ preserves
the weak order (see \cref{sec:basics}). The construction ensures
that $D=D_i(P)$ satisfies the hypotheses of \cref{lem:test}.
Among its nine labels are three nonloops $p,m,n$ such that $p$ is
parallel to exactly one of $m,n$. Consequently,
\[
 \sigma(D)=\bigl(r_D(\{p,m\}),r_D(\{p,n\})\bigr)
 \in\{(1,2),(2,1)\}.
\]
Both coordinates are nondecreasing in the weak order and their sum
is three. Thus comparable members of $\mathcal P$ have the same
list $(\sigma(D_i(P)))_{i=1}^q$, which is therefore constant on
each component. In the proof of \cref{prop:many} we index the
representations by binary words of length $q$. If two words differ
in position $i$, the induced matroids have different $i$th rank
pairs and hence lie in different components.

Lov\'asz \cite{Lovasz} and Mason \cite{Mason} studied matroid
analogues of products and powers. Recent work connects matroid
products with tropical geometry \cite{Anderson} and submodular
coupling \cite{Coupling}.

The rank condition in \cref{q:tensor} can change the answer even
for two copies of $U_{3,4}$.
Las Vergnas \cite[Proposition~3.1 and Lemma~3.2]{LV} used a rank-eight
product to rule out a freest product when smaller ranks are allowed.
For the same pair, the rank-nine products have a greatest element
\cite[Theorem~1.3]{BG}. B\'erczi et al.\ \cite[Section~1.2]{BG}
identified \cref{q:tensor} as open. Alexandersson et al.\
\cite[p.~33]{AALMS} recorded the affirmative answer as a conjecture.

\Cref{q:symmetric} is the full-rank formulation of Mason's question
given by Jackson and Tanigawa \cite[Question~7.1]{JT}. Omitting the
rank requirement gives the class of quasi symmetric powers. Even a
uniform matroid can have several maximal quasi symmetric squares
\cite[Section~2.3]{JT25}. For quasi symmetric powers, Mason's flat
condition \cite[pp.~551--554]{Mason} forces full rank in degree two
but is insufficient in each degree $d\ge3$
\cite[Theorems~2.1 and~2.3]{JT}. The remark after \cref{lem:symres}
shows that our component bounds persist when this condition replaces
the rank requirement.

\Cref{q:exterior} is the nonempty case of Mason's Problem~3.1
\cite[p.~551]{Mason}. The V\'amos matroid has no third exterior
power satisfying E1 and E2 \cite[Example~3.2]{Mason}. Taking $q=1$
in \cref{lem:trees} gives a rank-four matroid on $27$ points with
two exterior squares in different components. The case $k=r(M)-1$
concerns matroid adjoints \cite[Proposition~3.5]{Mason} and lies
outside the range of \cref{thm:mason} (see \cite[Conjecture~46]{FJK}).

For two copies of $U_{7,9}$, the generic tensor product in
characteristic zero is greatest among linearly representable tensor
products \cite[Corollary~1.3]{TyoLinear}, yet a strictly freer
tensor product exists \cite[Theorem~1.2 and Remark~4.5]{Tyo}.
The generic symmetric square of $U_{r,n}$ is not greatest for
$r\ge7$ and $n\ge2r-2$ \cite[Theorem~5.28]{CJJT}. Neither result
excludes a different greatest element. Our examples use nonuniform
matroids and leave the existence questions for two uniform factors
and for symmetric squares of uniform matroids unresolved
\cite[Conjectures~5.31 and~5.27]{CJJT}.

\Cref{sec:operations} develops the rank test. \Cref{sec:tensor}
applies it to tensor products and symmetric squares. In particular,
we construct a $40$-point matroid $B_{40}$ such that, whenever the
simplification of $A$ is not free, $\ten(A,B_{40})$ is either empty
or has a positive even number of components (\cref{cor:partner}).
\Cref{sec:ext} treats exterior powers.
\Cref{sec:many} combines the constructions to prove \cref{prop:many}.
Taking $q=1$ and $r+54$ points gives \cref{thm:mason}.

\section{Preliminaries and a rank-three configuration}\label{sec:operations}

\subsection{Definitions and basic results}\label{sec:basics}

For a matroid $M$, write $\cl_M$ for its closure operator, $M|X$ for
its restriction to $X\subseteq E(M)$, $M/C$ for its contraction by
$C\subseteq E(M)$, and $\si(M)$ for its simplification. A line is a
rank-two flat. In a representation, $\spn{X}$ denotes the linear span
of the columns indexed by $X$.

A \emph{tensor product} of matroids $A,B$ is a matroid $P$ on the
labeled set $E(A)\times E(B)$ such that
\begin{equation}\label{eq:rect}
 r_P(X\times Y)=r_A(X)r_B(Y)
 \qquad\text{for all $X\subseteq E(A)$ and $Y\subseteq E(B)$.}
\end{equation}
In particular, $r(P)=r(A)r(B)$; this is the full-rank convention used
throughout the paper. A row has the form $\{a\}\times E(B)$, and a
column has the form $E(A)\times\{b\}$. If $(a_x)$ and $(b_y)$ represent
$A,B$ over the same field, the vectors $a_x\otimes b_y$ represent a
tensor product: the span on $X\times Y$ is the tensor product of the
two corresponding spans. We call this the product \emph{induced} by
the representations.

For loopless $A,B$, Las Vergnas \cite{LV} showed that \eqref{eq:rect}
is equivalent to the conjunction of $r(P)=r(A)r(B)$ and the following
row and column conditions: the natural projections identify each row
restriction with $B$ and each column restriction with $A$. Moreover,
$F\times G$ is a flat of $P$ whenever $F,G$ are flats of $A,B$,
respectively \cite[Propositions~2.3 and~2.4]{BG}.

For a finite set $E$ and an integer $d\ge0$, let $\Sy^d E$ be the set
of $d$-element multisets on $E$, identified with degree-$d$ monomials
in commuting variables indexed by $E$. Thus $\Sy^0E=\{1\}$.
For sets of monomials $U,V$, put $U\cdot V=\{uv:u\in U,\ v\in V\}$;
when one factor is a single monomial $w$, write $wV$.
Let $M$ be loopless of rank $r$ on $E$, and let $d\ge1$.
A \emph{$d$th symmetric power} of $M$ is a matroid $P$ on $\Sy^dE$
of rank $\binom{r+d-1}{d}$ satisfying the following conditions
(see \cite[Definition~2.12]{Anderson} and \cite[Section~1.1]{JT}).
\begin{enumerate}
\item For each $w\in\Sy^{d-1}E$, the map $x\mapsto wx$ is an
isomorphism from $M$ to $P|wE$.
\item For each $1\le i<d$, the matroid on $\Sy^iE$ obtained from
$P|w\Sy^iE$ by the relabeling $wu\mapsto u$ is independent of the
choice of $w\in\Sy^{d-i}E$.
\end{enumerate}
If $M$ has loops, apply this definition to its nonloop restriction
and declare every monomial containing a loop to be a loop.

To obtain the symmetric power induced by a representation, regard
its columns as linear forms in $r$ variables and use the coefficient
vectors of their degree-$d$ products. Products of the forms indexed
by a basis of $M$ form a basis of the space of homogeneous degree-$d$
polynomials, which gives the required rank. Multiplication by a
nonzero polynomial is injective, so conditions \textup{(i)} and
\textup{(ii)} hold over every field.

For $1\le k\le r(M)$, let $\Fl_k(M)$ be the set of rank-$k$ flats.
If $I$ is independent, put $[I]_M=\cl_M(I)$, omitting the subscript
when the underlying matroid is clear. For an independent pair $a,b$,
write $ab=[\{a,b\}]_M$ when it is used as a label of an exterior
square. Such a label is a line of $M$, whereas $ab$ in a symmetric
square denotes a monomial; the construction under discussion will
always be specified.

A \emph{$k$th exterior power} of a rank-$r$ matroid $M$ is a simple
matroid $P$ on $\Fl_k(M)$ satisfying Mason's axioms
\cite[pp.~541--542]{Mason}:
\begin{enumerate}[label=\textup{E\arabic*.},leftmargin=2.6em]
\item For every rank-$(k-1)$ flat $F$, the restriction of $P$ to
$\{G\in\Fl_k(M):F\subseteq G\}$ is isomorphic to $\si(M/F)$.
The isomorphism sends the nonloop parallel class of $x$ in $M/F$
to the flat $\cl_M(F\cup\{x\})$.
\item For every rank-$(r-k)$ flat $F$, the set
$\mathcal N_F=\{G\in\Fl_k(M):r_M(F\cup G)<r\}$ is a flat of $P$.
\end{enumerate}
Given a representation of $M$ in an $r$-dimensional space $V$, choose
an ordered basis $I$ of each $G\in\Fl_k(M)$ and assign to $G$ the
wedge of its columns. A different ordered basis of the same flat
changes this vector by a nonzero scalar, and different flats give
nonproportional vectors. These vectors therefore define a simple
matroid on $\Fl_k(M)$.
For E1, wedging with a basis of $\spn{F}$ embeds
$V/\spn{F}$ into $\bigwedge^kV$. For E2, wedging with a basis of a
rank-$(r-k)$ flat $F$ gives a nonzero linear functional on
$\bigwedge^kV$, whose zero set among the labels is exactly
$\mathcal N_F$. Thus the induced exterior power satisfies both axioms.

An order-preserving map between finite posets sends each connected
component into one connected component: comparable elements have
comparable images, and comparable elements can be joined by a chain
of covers. We obtain such maps by taking minors on fixed sets of
labels. Restriction preserves the weak order. Contraction by a fixed
set $C$ also preserves it on any family for which $r_P(C)$ is constant,
because, for $X\subseteq E(P)\setminus C$,
\[
 r_{P/C}(X)=r_P(C\cup X)-r_P(C).
\]
Contraction preserves every spanning relation among the remaining
labels. We will use the following precise consequence. If matroids
$N,N'$ on the same set $X$ satisfy
$\cl_N(J)\subseteq\cl_{N'}(J)$ for every $J\subseteq X$ and
$r(N)=r(N')$, then $N=N'$. Indeed, each basis of $N$ spans $N'$ and
has size $r(N')$, so it remains a basis. Conversely, the closure
inclusions ensure that every $N$-dependent set remains dependent.

\begin{lemma}\statementanchor\label[lemma]{lem:symres}%
Let $M$ be loopless, let $d\ge1$, let $P\in\Sp_d(M)$, and let $B$
be a basis of $M$. Then $\Sy^dB$ is a basis of $P$.
For $1\le i\le d$, $w\in\Sy^{d-i}E(M)$, and $X\subseteq E(M)$,
the restriction $P|w\Sy^iX$, relabeled by $wu\mapsto u$, belongs
to $\Sp_i(M|X)$. For fixed $i,w,X$, this operation preserves the
weak order and sends induced powers to the powers induced by the
restricted representations.
\end{lemma}
\begin{proof}
Condition \textup{(i)} allows any letter of a monomial to be
replaced, for the purpose of spanning, by elements of $B$.
Induction on the number of letters outside $B$ shows that $\Sy^dB$
spans $P$. Its size is $\binom{r(M)+d-1}{d}=r(P)$, so it is a
basis \cite[Proposition~2.25(ii)]{Anderson}.

The same argument, leaving $w$ fixed, shows that $w\Sy^iB$ spans
$w\Sy^iE(M)$. If all letters of $w$ lie in $B$, then $w\Sy^iB$
is a subset of the basis $\Sy^dB$ and hence is independent.
For $i<d$, condition \textup{(ii)} transfers this independence to
every choice of $w$; for $i=d$, the only choice is $w=1$.
Now extend a basis $B_X$ of $M|X$ to a basis of $M$.
It follows that $w\Sy^iB_X$ is independent, and condition
\textup{(i)} shows that it spans $w\Sy^iX$. The relabeled
restriction therefore has rank $\binom{r_M(X)+i-1}{i}$.
Its two defining conditions follow from those of $P$ by multiplying
each fixed monomial factor by $w$.

Restriction and relabeling preserve the weak order.
For induced powers, multiplication by the nonzero polynomial
represented by $w$ is injective, so cancellation gives precisely
the power induced by the restricted representation.
\end{proof}

\begin{remark}
We explain the relation to Mason's original formulations.
For a loopless matroid $M$ on $E$, the component bounds for symmetric
powers remain valid if the rank requirement is replaced by the
condition that $F\cdot\Sy^{d-1}E$ be a flat for every flat $F$ of $M$,
while conditions \textup{(i)} and \textup{(ii)} are retained.
Every full-rank symmetric power satisfies this flat condition
\cite[Proposition~2.21]{Anderson}.
To see the converse implication needed for our bounds, let $P$
satisfy the two conditions and the flat condition, with $d\ge2$.
Canceling a monomial $w$ of degree $d-2$ gives a matroid $Q$ on
$\Sy^2E$, independent of $w$ by \textup{(ii)} when $d>2$.
For $d=2$, take $w=1$ and $Q=P$.
For a proper flat $F$, choose $x\notin F$ and set $w=x^{d-2}$.
The equality
\[
 (F\cdot\Sy^{d-1}E)\cap(w\Sy^2E)=w(F\cdot E)
\]
shows that $F\cdot E$ is a flat of $Q$.
Thus $Q$ satisfies condition \textup{(i)} in degree two and Mason's
flat condition, so $Q\in\Sp_2(M)$ by \cite[Theorem~2.1]{JT}.
Cancellation is order-preserving and sends an induced power to its
induced square. Induced powers whose canceled squares lie in distinct
components of $\Sp_2(M)$ therefore also lie in distinct components
under the enlarged definition.

For loopless $A,B$, the flat property following \eqref{eq:rect}
gives Mason's rectangle condition \cite[pp.~538--539]{Mason}.
If $Q$ satisfies his row and column conditions, the Cartesian product
of a basis of $A$ and a basis of $B$ spans $Q$, by successive spanning
within columns and rows. Hence $r(Q)\le r(A)r(B)$.
If $P\in\ten(A,B)$ and $P\wk Q$, the reverse inequality follows
from $r(P)=r(A)r(B)$. The criterion of Las Vergnas then gives
$Q\in\ten(A,B)$. Consequently, two products in distinct components
of $\ten(A,B)$ cannot have a common upper bound even in this larger
class. This is sufficient to rule out a freest member there as well.
\end{remark}

\begin{lemma}\statementanchor\label[lemma]{lem:extbasis}%
Let $M$ be a matroid, let $1\le k\le r(M)$, and let $P$ be a simple
matroid on $\Fl_k(M)$ satisfying E1. For every basis $B$ of $M$,
the labels $[I]$ with $I\in\binom{B}{k}$ span $P$.
Axiom E2 holds if and only if $r(P)=\binom{r(M)}{k}$, in which
case these labels form a basis.
\end{lemma}
\begin{proof}
Represent a label by an independent $k$-set $J$ of $M$.
If $x\in J\setminus B$, apply E1 at $\cl_M(J\setminus\{x\})$.
Since $B$ spans $M$, the labels obtained by replacing $x$ with
elements of $B$ span $[J]$; dependent replacements contribute no
label and are omitted. Each replacement decreases the number of
elements outside $B$, so induction proves spanning.
If E2 holds, then for each $I\in\binom{B}{k}$ the flat
$\mathcal N_{\cl_M(B\setminus I)}$ contains all the other labels
from $\binom{B}{k}$ but not $[I]$. Thus none of these labels is
spanned by the others. They are independent and form a basis.

Conversely, suppose $r(P)=\binom{r(M)}{k}$.
Fix a rank-$(r(M)-k)$ flat $F$, choose a basis $D$ of $F$, and
let $[I]\notin\mathcal N_F$. Then $B=D\sqcup I$ is a basis of $M$.
The labels from $\binom{B}{k}$ form a basis of $P$ by the rank
assumption and the spanning assertion. Among these $k$-sets, only
$I$ is disjoint from $D$. The labels indexed by sets meeting $D$
therefore span a hyperplane $H$ of $P$ that does not contain $[I]$.

For $[J]\in\mathcal N_F$, choose an independent $k$-set $J$
representing this label, and let $T$ be a basis of
$(M/F)|(J\setminus F)$. Then $|T|<k$ and
$J\subseteq\cl_M(D\cup T)$. Choose $x\in J\setminus T$.
Applying E1 at $\cl_M(J\setminus\{x\})$ shows that $[J]$ is
spanned by labels obtained by replacing $x$ with elements of $D$.
For each resulting label, retain that element of $D$ and apply the
first spanning argument to the other entries. The resulting basis
labels all meet $D$, so $[J]\in H$.
Thus $\mathcal N_F\subseteq H$ and
$[I]\notin\cl_P(\mathcal N_F)$. This holds for every label outside
$\mathcal N_F$, proving that $\mathcal N_F$ is a flat.
\end{proof}

The next lemma passes from higher exterior powers to exterior
squares by fixing $k-2$ elements. It is a form of Mason's contraction
property \cite[p.~547, Proposition~3.3]{Mason}.

\begin{lemma}\statementanchor\label[lemma]{lem:slice}%
Let $N$ be a matroid, let $2\le k\le r(N)$, let $J$ be an independent
$(k-2)$-subset of $E(N)$, and let $U\subseteq E(N)\setminus J$.
Put $M=(N/J)|U$ and suppose $r(M)\ge2$.
For $P\in\Ex_k(N)$, restrict to the labels
\[
 [J\cup\{a,b\}]_N\qquad(a,b\in U,\ r_M(\{a,b\})=2)
\]
and relabel each of them as the line $ab$ of $M$.
The resulting matroid belongs to $\Ex_2(M)$.
This operation preserves the weak order and sends an induced exterior
power to the exterior square induced by the corresponding representation
of $M$.
In particular, if $s=r_N(U)\ge2$ and $2\le k\le r(N)-s+2$, one can
choose $J$ so as to obtain an order-preserving map
$\Ex_k(N)\to\Ex_2(N|U)$.
\end{lemma}
\begin{proof}
For $X\subseteq U$, the contraction formula gives
\[
 \cl_M(X)=\cl_N(J\cup X)\cap U.
\]
Thus $[J\cup\{a,b\}]_N\cap U$ is precisely the line $ab$ of $M$.
Conversely, adjoining $J$ to this line and taking closure in $N$
recovers $[J\cup\{a,b\}]_N$. The proposed identification is therefore
a bijection of the label sets.
For a nonloop $a$ of $M$, put $F=\cl_N(J\cup\{a\})$.
By E1 at $F$, the labels containing $F$ form a copy of $\si(N/F)$.
The selected labels among them correspond to the nonloop parallel
classes of $N/F$ that meet $U$. Restricting to these classes gives
$\si(M/a)$, since $M/a=(N/(J\cup\{a\}))|(U\setminus\{a\})$
and the elements of $F\setminus(J\cup\{a\})$ are loops after
contracting $J\cup\{a\}$.

Let $B$ be a basis of $M$. Extend the independent set $J\cup B$
to a basis of $N$. By \cref{lem:extbasis}, the selected labels from
pairs of $B$ are independent in $P$. They span the selected
restriction by the E1 spanning argument in the same lemma.
Its rank is therefore $\binom{r(M)}2$, and \cref{lem:extbasis}
implies E2. Restriction to fixed labels and relabeling preserve
the weak order. For a representation, wedging with the columns
indexed by $J$ embeds the second exterior power of the quotient
space into the $k$th exterior power of the original space.
Up to nonzero scalar multiples, the selected vectors are the images
of the corresponding wedges for $M$.

For the last assertion, extend a basis of $N|U$ to a basis of $N$
and choose $k-2$ of the $r(N)-s$ added elements as $J$.
Then $r_N(U\cup J)=s+|J|$, so $(N/J)|U=N|U$.
In every representation, the quotient map is injective on the span
of the columns indexed by $U$, as required.
\end{proof}

We use generic choices over a fixed infinite field $K$.
Here a generic choice of finitely many parameters means one avoiding
the zero sets of the finitely many nonzero polynomials over $K$
specified in the argument. Such a choice exists because $K$ is infinite.
Nonzero minors can therefore be preserved simultaneously under
specialization; when coordinates are rational functions, we also
exclude the zeros of their denominators. The independence of a
constructed matroid from the field is established separately by
describing its ranks or bases.

The following generic-rank formula is a linear consequence of
Rado's theorem on independent transversals \cite{Rado}; see also
the partial-transversal criterion in \cite[p.~1324]{Welsh}.
We include a short proof.

\begin{lemma}\statementanchor\label[lemma]{lem:generic}%
Let $F$ and $D_i$ for $i\in I$ be subspaces of a finite-dimensional
vector space over an infinite field, with $I$ finite.
If the vectors $v_i\in D_i$ are chosen independently and generically,
then
\begin{equation}\label{eq:generic}
 \dim\big(F+\spn{v_i:i\in I}\big)
 =\min_{J\subseteq I}\left(|I-J|+\dim\left(F+\sum_{j\in J}D_j\right)\right).
\end{equation}
\end{lemma}
\begin{proof}
The assertion is immediate when $I=\varnothing$. Suppose $I\ne\varnothing$,
fix $i\in I$, and put $U=\spn{v_j:j\in I\setminus\{i\}}$.
After the other vectors have been chosen, a generic vector of $D_i$
raises the dimension of $F+U$ by one unless $D_i\subseteq F+U$.
Consequently
\[
 \dim(F+U+\spn{v_i})
 =\min\{1+\dim(F+U),\dim(F+D_i+U)\}.
\]
Induction on $|I|$ applies to the two terms with fixed subspaces
$F$ and $F+D_i$, respectively. The generic choices can satisfy
both formulas simultaneously. The first term gives the subsets
$J$ not containing $i$, and the second gives those containing $i$.
\end{proof}

We also use the rank criterion for $3$-connectivity: a matroid $M$
on at least four elements is $3$-connected if and only if
$r_M(X)+r_M(Y)\ge r(M)+2$ for every partition $E(M)=X\sqcup Y$
with $|X|,|Y|\ge2$ \cite[Section~8.1]{Oxley}.

\subsection{A rank test on nine labels}\label{sec:test}

Consider the nine distinct labels $p,\ell_1,\ell_2,r_1,r_2,f,h,m,n$
and the five subsets listed below. On $C_0$ prescribe the simple
rank-three matroid whose only lines of size at least three are
$\{p,\ell_1,\ell_2\}$ and $\{p,r_1,r_2\}$.
On each of $C_1,C_2,C_3,C_4$ prescribe the uniform rank-two matroid.
\begingroup
\predisplaypenalty=0
\begin{equation}\label{eq:pieces}
\begin{array}{ccl}
\toprule
 &\text{Rank}&\text{Labels}\\
\midrule
 C_0&3&p,\ell_1,\ell_2,r_1,r_2\\
 C_1&2&f,h,m,n\\
 C_2&2&p,f,h\\
 C_3&2&\ell_1,\ell_2,m\\
 C_4&2&r_1,r_2,n\\
\bottomrule
\end{array}
\end{equation}
\endgroup
Neither $\{p,m\}$ nor $\{p,n\}$ is contained in any prescribed subset.
The next lemma determines the possible ranks of these two pairs.

\begin{lemma}\statementanchor\label[lemma]{lem:test}%
Let $D$ be a matroid on the nine labels above, with the prescribed
restrictions on $C_0,C_1$, and suppose that
$p\in\cl_D(\{f,h\})$, $m\in\cl_D(\{\ell_1,\ell_2\})$, and
$n\in\cl_D(\{r_1,r_2\})$. Then
\begin{equation}\label{eq:pair}
 \sigma(D)=\big(r_D(\{p,m\}),r_D(\{p,n\})\big)
 \in\{(2,1),(1,2)\}.
\end{equation}
In any family of such matroids ordered by the weak order, $\sigma$
is constant on each connected component.
Both values occur among rank-three matroids with all five prescribed
restrictions that are representable over any given infinite field.
\end{lemma}
\begin{proof}
Pass to the simplification and identify parallel labels with their
common point. Let $L,R$ be the lines through $p$ determined by
$\ell_1,\ell_2$ and $r_1,r_2$, respectively, and let $F$ be the
line through $f,h$. The prescribed restriction on $C_0$ ensures
that $L\ne R$ and $L\cap R=\{p\}$ in the simplification.
If $m\ne p$, the distinct points $p,m$ lie on both $F$ and $L$,
so $F=L$. Since $n\in F\cap R$, this gives $n=p$.
If $m=p$, then $n\ne p$ because $m,n$ are distinct in the simple
restriction on $C_1$. This proves \eqref{eq:pair}.
For comparable matroids both coordinates of $\sigma$ are
nondecreasing, while their sum is always three. They are therefore
equal on comparable matroids, and hence on each component.

For representability, work in the projective plane over an infinite
field $K$. Choose two lines $L,R$ meeting at $p$, distinct points
$\ell_1,\ell_2\in L\setminus\{p\}$, and distinct points
$r_1,r_2\in R\setminus\{p\}$.
First assign the label $n$ to $p$ and choose distinct new points
$f,h,m$ on $L$. For the second realization, assign $m$ to $p$ and
choose distinct new points $f,h,n$ on $R$.
The infinitude of $K$ permits these choices, and each realization
has all five prescribed restrictions; see \cref{fig:two}.
\end{proof}

\noindent\begin{minipage}{\linewidth}
\captionsetup{type=figure}
\centering
\begin{tikzpicture}[x=1cm,y=1cm, every node/.style={font=\small},
  spot/.style={circle,draw=none,fill=ink,inner sep=1.7pt},
  active/.style={circle,draw=none,fill=accent,inner sep=2pt}]
\foreach \shift/\sg/\atp/\away/\val in {0/1/n/m/{(2,1)},7.15/-1/m/n/{(1,2)}}{
 \begin{scope}[shift={(\shift,0)}]
  \draw[ink!80,line width=.75pt] (0,0)--(5.55,1.887);
  \draw[ink!80,line width=.75pt] (0,0)--(5.55,-1.887);
  \draw[accent,line width=1.15pt] (0,0)--(5.55,{\sg*1.887});
  \node[spot,label=left:{$p=\atp$}] at (0,0) {};
  \foreach \xx/\id in {1/1,5.05/2}{
   \node[spot,label=above:{$\ell_{\id}$}] at (\xx,{.34*\xx}) {};
   \node[spot,label=below:{$r_{\id}$}] at (\xx,{-.34*\xx}) {};
  }
  \foreach \xx/\sym in {2.03/f,3.02/\away,4.04/h}{
   \node[active] at (\xx,{\sg*.34*\xx}) {};
   \node[text=accent] at (\xx,{\sg*(.34*\xx+.34)}) {$\sym$};
  }
  \node[fill=white,inner sep=1pt] at (3.45,0) {$\sigma=\val$};
 \end{scope}
}
\end{tikzpicture}
\captionsetup{skip=6pt,width=.76\linewidth,justification=raggedright,singlelinecheck=false}
\caption{Two realizations of \eqref{eq:pieces}, with $n=p$ (left) and $m=p$ (right).}
\label{fig:two}
\end{minipage}\par

\section{Tensor products and symmetric squares}\label{sec:tensor}\label{sec:small}

We construct a $40$-point matroid $B_{40}$ for which the weak order
on tensor products with the triangle $T=U_{2,3}$ is disconnected.
Adding one point gives a matroid whose symmetric squares also form
a disconnected poset. In both constructions, two rows
supply the spanning relations in \cref{lem:test}, and contracting
selected elements of the third row identifies corresponding labels.
Label $T$ by $x,y,z$. For $P\in\ten(T,B)$, write
$x_a=(x,a)$ and $x_U=\{x_a:a\in U\}$ for $U\subseteq E(B)$,
and similarly for $y,z$.

\begin{lemma}\statementanchor\label[lemma]{lem:fourcells}%
Let $B$ be loopless of rank $N$ with basis $A\sqcup\{d_1,\ldots,d_4\}$,
and let $X,Y\subseteq E(B)$ with $X\cup Y$ spanning $B$.
For $1\le i\le4$, let $Z_i$ be the hyperplane spanned by this basis
with $d_i$ omitted. Suppose $Z_i$ contains sets $L_i\subseteq X$
and $R_i\subseteq Y$ such that
\[
 r_B(L_i)=r_B(X)-1,\qquad r_B(R_i)=r_B(Y)-1,\qquad
 r_B(L_i\cup R_i)=N-2.
\]
For every $P\in\ten(T,B)$, the four elements $z_{d_1},\ldots,z_{d_4}$
form a basis of $P/C$, where $C=x_X\cup y_Y\cup z_A$.
In particular, $r_P(C)=2N-4$.
\end{lemma}

\begin{proof}
The set $C\cup\{z_{d_1},\ldots,z_{d_4}\}$ spans the $z$-row.
Over $X$ it also contains the $x$-row, and over $Y$ it contains
the $y$-row. The column triangles then supply both rows over
$X\cup Y$, which spans $B$. Thus this set spans $P$.

Fix $i$. By \eqref{eq:rect}, the rectangle
$E(T)\times(L_i\cup R_i)$ has rank $2N-4$.
Starting from this rectangle, at most one additional element in each
of the three rows suffices to span $x_X$, $y_Y$ and $z_{Z_i}$,
respectively. Indeed, $L_i,R_i,L_i\cup R_i$ have corank one in
$X,Y,Z_i$. The resulting set has rank at most $2N-1$ and spans
$C\cup\{z_{d_j}:j\ne i\}$. Since $r(P)=2N$, omitting $z_{d_i}$
from the spanning set above reduces its rank. This holds for each
$i$, so the four elements form a basis after contracting $C$.
\end{proof}

Let $I=C_0\cup C_1$ be the nine labels in \eqref{eq:pieces}, and put
$F=C_1$. Let $A_1$ be the direct sum of the prescribed restrictions
to $C_0,C_1$, and let $A_2$ be the direct sum of those to $C_2,C_3,C_4$.
Thus $r(A_1)=5$ and $r(A_2)=6$. Starting with a basis of $C_0$,
repeatedly applying the two closure operators gives all of $I$:
first $C_0$, then $m,n$ through $C_3,C_4$, and finally $f,h$ through
$C_1$.

Over an infinite field, choose the realization with $n=p$ from
\cref{lem:test}, with columns $(w_e^0:e\in I)$.
Copying the columns into the respective direct summands gives
representations $(u_e^0)$ and $(v_e^0)$ of $A_1,A_2$.
Summing the inclusions of the summands gives linear maps from their
column spans onto the common three-dimensional span of the $w_e^0$.
Adjoin a label $*$ and use the same independent generic scalars $t_e$
to lift the three lists:
\[
 u_e=(u_e^0,t_e),\qquad v_e=(v_e^0,t_e),\qquad w_e=(w_e^0,t_e)
 \qquad(e\in I).
\]
Represent $*$ by the last unit vector in each list. Put
$I^+=I\cup\{*\}$ and $F^+=F\cup\{*\}$. The lifted spans $U,V,W$
have dimensions $6,7,4$. The maps extend to surjections
$\varphi:U\to W$ and $\psi:V\to W$ satisfying
$\varphi(u_e)=\psi(v_e)=w_e$.
For $J\subseteq I^+$, write $U_J=\spn{u_e:e\in J}$ and
$V_J=\spn{v_e:e\in J}$. Column symbols will also denote their labels.

\begin{lemma}\statementanchor\label[lemma]{lem:liftedfactor}%
There is a simple rank-$14$ matroid $B_0$ with designated sets
$X,Y,L_i,R_i$ satisfying the hypotheses of \cref{lem:fourcells},
with $A=\{c_e:e\in I^+\}$ and $d_i\in Y$ for $1\le i\le4$.
The labeled matroid and these sets are independent of the chosen
realization and field. For each choice above, $B_0$ has a representation
in which $c_e,d_i$ project to $u_e,s_i$ modulo the span of $X$
and to $v_e,0$ modulo the span of $Y$, where $s_1,\ldots,s_4$
form a basis of a subspace $S\subseteq U$ containing $U_{F^+}$.
\end{lemma}

\begin{proof}
The lifted source matroids are fixed. For $J\subseteq I$, genericity
of the extra row gives ranks
$\min\{|J|,r_{A_1}(J)+1\}$ and $r_{A_1}(J)+1$ for $J$ and
$J\cup\{*\}$, respectively. The same formulas hold with $A_2$
in place of $A_1$. The vectors $w_e$, including $w_*$, are pairwise
nonproportional.

In $U\oplus V$ we have
\begin{equation}\label{eq:pairkernel}
 \spn{(u_e,v_e):e\in I^+}
 =\ker\big((u,v)\mapsto\varphi(u)-\psi(v)\big).
\end{equation}
To prove this, take the quotient by the span on the left.
The images of $(u_e,0)$ and $(0,-v_e)$ agree, so their common images
satisfy both lifted systems of linear relations and span the quotient.
Adjoining $*$ to a basis of $C_0$ spans these images: each original
closure relation lifts to a relation involving the same labels and
possibly $*$. The preceding sequence of closures therefore gives
all of $I^+$. The quotient has dimension at most four.
On the other hand, the displayed map vanishes on the left-hand span
and maps onto the four-dimensional space $W$. The quotient consequently
has dimension four, proving \eqref{eq:pairkernel}.

The ten pairs have rank $6+7-4=9$. Take a one-dimensional space $H$
and set
\[
 D_0=U\oplus V\oplus H,\qquad
 \delta(u,v,\eta)=\varphi(u)-\psi(v).
\]
Choose nine of the pairs as a basis of their span. For these labels
put $\eta_e=0$, and for the remaining label choose a nonzero
$\eta_e\in H$. Then $c_e=(u_e,v_e,\eta_e)$, for $e\in I^+$,
form a basis of the ten-dimensional space $\ker\delta$.
Their independence follows by projecting a relation first onto $H$
and then onto $U\oplus V$.

The restriction of $\varphi$ to $U_{F^+}$ is injective, since both
its domain and image have dimension three. Extend $U_{F^+}$
generically to a four-dimensional subspace $S\subseteq U$ on which
$\varphi$ is an isomorphism. Choose a generic basis $s_1,\ldots,s_4$
of $S$ and put $d_i=(s_i,0,0)$. The ten $c_e$ and four $d_i$
form a basis of $D_0$, because the images $\delta(d_i)=\varphi(s_i)$
form a basis of $W$.
Choose this basis so that every independent set of at most three
vectors among the $w_e$ remains independent on every set of the
same number of coordinates of $W$. Each required minor is nonzero
for some basis, obtained by extending the relevant vectors to a
basis and placing them in the selected coordinates. All requirements
can therefore be met simultaneously by a generic basis.
In particular, every coordinate of every $w_e$ is nonzero, and every
pair remains independent on any two coordinates.
Let $\varphi_j,\psi_j,\delta_j$ denote the coordinate functionals.

Let $\operatorname{pr}_U:D_0\to U$ and
$\operatorname{pr}_V:D_0\to V$ be the coordinate projections, and put
\[
 \widehat{X}=\ker\operatorname{pr}_U,\qquad
 \widehat{Y}=\ker\operatorname{pr}_V,\qquad
 \widehat{Z}_j=\ker\delta_j,\qquad
 \widehat{L}_j=\widehat{X}\cap\widehat{Z}_j,\qquad
 \widehat{R}_j=\widehat{Y}\cap\widehat{Z}_j.
\]
Their dimensions are $8,7,13,7,6$, respectively.
Include seven independent generic columns in each $\widehat{L}_j$.
In each $\widehat{R}_j$, complete the three $d_i$ with $i\ne j$
to a basis by three generic columns. All added columns have distinct
labels and are chosen independently. Since their prescribed subspaces
have dimension at least six, genericity also excludes loops and
parallel pairs. The resulting matroid $B_0$ is simple.

For each named subspace $\widehat{Q}$, write $Q$ for the set of labels
of the columns lying in $\widehat{Q}$. Thus $X,Y,Z_j,L_j,R_j$ are flats of
$B_0$. The chosen columns span $\widehat{L}_j,\widehat{R}_j$, and hence
$\widehat{X},\widehat{Y}$. The basis with $d_j$ omitted spans
$\widehat{Z}_j$. Moreover, $\widehat{L}_j+\widehat{R}_j$ has codimension
two in $D_0$, being defined by
$\psi_j(v)=\varphi_j(u)=0$.
Since $\widehat{X}+\widehat{Y}=D_0$, these dimensions verify all
hypotheses of \cref{lem:fourcells}.
The coordinate projections give the stated representations of
$B_0/X$ and $B_0/Y$ on the designated columns.

We next prove that the labeled matroid is independent of the realization
and field. By \eqref{eq:generic}, it is enough to determine the ranks
of selected $c_e,d_i$ modulo sums of the prescribed subspaces
$\widehat{L}_j,\widehat{R}_j$. A sum of $\widehat{L}_j$ is $0$, one
$\widehat{L}_j$, or $\widehat{X}$, because any two distinct
$\widehat{L}_j$ span $\widehat{X}$. The analogous possibilities on the
other side are $0,\widehat{R}_j,\widehat{Y}$. Their dimensions depend
only on the coordinate equations above.
Let $J\subseteq I^+$ and $J'\subseteq\{1,2,3,4\}$ index the
selected $c_e$ and $d_i$.

With no prescribed subspace present, the selected columns are part
of a basis. Modulo $\widehat{X}$, their rank is
$\dim(U_J+\spn{s_i:i\in J'})$.
The quotient by $\widehat{L}_j$ is given by
$(u,v,\eta)\mapsto(u,\psi_j(v))$.
The $c_e$ span the graph of $\varphi_j$ on $U_J$, and the $d_i$
span $\spn{(s_i,0):i\in J'}$. The intersection of these two spans
has dimension
\[
 \dim\big(U_J\cap\spn{s_i:i\in J'-\{j\}}\big),
\]
since $\varphi_j(s_i)$ is $1$ for $i=j$ and $0$ otherwise.
These dimensions are determined by the lifted source matroid:
genericity of $S$ gives
$\dim(U_J+S)=\min\{6,\dim U_{J\cup F^+}+1\}$, and the span of
any $l$ members of a generic basis of $S$ meets $U_J$ in dimension
$\max\{0,l+\dim(U_J\cap S)-4\}$.
Modulo $\widehat{Y}$, the rank is $\dim V_J$.
Modulo $\widehat{R}_j$, the $c_e$ span the graph of $\psi_j$ on
$V_J$, and the $d_i$ contribute one additional dimension exactly
when $j\in J'$.

When both sides are present, the quotient by
$\widehat{L}_i+\widehat{R}_j$ is given by
$(u,v,\eta)\mapsto(\psi_i(v),\varphi_j(u))$.
Replacing $\widehat{L}_i$ by $\widehat{X}$ deletes the first coordinate;
replacing $\widehat{R}_j$ by $\widehat{Y}$ deletes the second.
If $d_j$ is selected and the second coordinate remains, it spans
that coordinate axis. Count this dimension and project away the axis.
The remaining coordinates of the $c_e$ are coordinates of $w_e$.
Their rank is the smaller of $|J|$ and the number of distinct
coordinate indices remaining: repeated indices give the same
coordinate, and distinct pairs are independent by the basis choice.
Thus every required rank is fixed. Formula \eqref{eq:generic}
determines $B_0$, and the fixed lists of labels spanning the named
subspaces determine the designated flats as well.
\end{proof}

\begin{proposition}\statementanchor\label[proposition]{prop:forty}%
There is a simple $3$-connected rank-$14$ matroid $B_{40}$ on $40$ points
such that a fixed minor $D_P$ of each $P\in\ten(T,B_{40})$ satisfies
the hypotheses of \cref{lem:test}. The map $P\mapsto D_P$ preserves
the weak order. There is an involution $\tau\in\operatorname{Aut}(B_{40})$
such that relabeling the second factor by $\tau$ interchanges the
two entries of $\sigma(D_P)$. Over every infinite field, a
representation of $B_{40}$ and its relabeling by $\tau$, paired
with the same representation of $T$, induce products attaining
the two distinct rank pairs.
\end{proposition}

\begin{proof}
Use the construction of \cref{lem:liftedfactor}, replacing only the
columns in $\widehat{X}$. Set $N=14$. For $i<j$, put
$\widehat{L}_{ij}=\widehat{L}_i\cap\widehat{L}_j$.
In each $\widehat{L}_{ij}$ choose two generic columns, and choose
one more in each of $\widehat{L}_{12},\widehat{L}_{34}$.
Keep the ten $c_e$ and the sixteen columns in $\widehat{Y}$
(the four $d_i$ and the twelve generic columns in the $\widehat{R}_i$).
These forty columns define a rank-$14$ matroid $B_{40}$.
Every added column is generic in a six-dimensional subspace, so the
matroid is simple. As before, we omit the hats to denote the
corresponding sets of column labels.

Assign to each generic column its prescribed subspace and to each
fixed $c_e,d_i$ its one-dimensional span.
By \eqref{eq:generic}, a set of columns is independent if and only
if each subset has size at most the dimension of the sum of its
assigned subspaces. This criterion also applies to the fixed columns:
rescaling them generically in their one-dimensional spans does not
change any dependence.
The fourteen columns in $X$ are uniform of rank eight.
Indeed, a single $\widehat{L}_{ij}$ has dimension six and receives
at most three columns. A family of at least two distinct pair
subspaces spans $\widehat{L}_i$ if all its index pairs contain $i$,
and spans $\widehat{X}$ otherwise. Exactly seven columns are assigned
to the three pair subspaces with index $i$.
Thus every set of at most eight columns meets the criterion,
and the seven columns indexed by $L_i$ span $\widehat{L}_i$.

Let $\pi=(\ell_1\,r_1)(\ell_2\,r_2)(m\,n)$ on $I^+$, fixing
all other labels. It preserves $A_1,A_2$ and $F$.
We show that the involution $\tau$ sending $c_e$ to $c_{\pi(e)}$
and fixing all other columns preserves $B_{40}$.
Use $J,J'$ for the selected fixed columns as in
\cref{lem:liftedfactor}. Sums of assigned subspaces already considered
there have unchanged dimensions under $\pi$, since their dimensions
depend only on the two source rank functions and $F$.
The additional possibility on the $X$ side is a single
$\widehat{L}_{ij}$.
Modulo this subspace, the $c_e$ span the graph of
$(\varphi_i,\varphi_j)$ on $U_J$. Its intersection with the span
of the selected $d_\ell$ has dimension
$\dim(U_J\cap\spn{s_\ell:\ell\in J'-\{i,j\}})$.
The generic-intersection formulas above show that this dimension
is also invariant under $\pi$.

The quotient by $\widehat{L}_{ij}+\widehat{Y}$ is given by
$(u,v,\eta)\mapsto(\psi_i(v),\psi_j(v))$.
All $d_\ell$ vanish, and the selected $c_e$ have rank
$\min\{2,|J|\}$ by the coordinate choice.
Modulo $\widehat{L}_{ij}+\widehat{R}_k$, the coordinates are
$(\psi_i(v),\psi_j(v),\varphi_k(u))$.
If $k\in J'$, the column $d_k$ spans the third coordinate axis.
Modulo this axis the selected columns have rank $\min\{2,|J|\}$,
so their rank modulo $\widehat{L}_{ij}+\widehat{R}_k$ is
$1+\min\{2,|J|\}$.
If $k\notin J'$ and $k\in\{i,j\}$, all selected $d_\ell$ vanish
and the third coordinate of each $c_e$ repeats one of the first two,
so the rank is $\min\{2,|J|\}$.

Suppose $k\notin\{i,j\}\cup J'$. The selected $d_\ell$ again vanish.
The coordinate choice makes the projected rank
$\min\{3,\dim\spn{w_e:e\in J}\}$.
Every pair of $w_e$ is independent. Any four labels contain at least
three old labels; these have rank at least two before lifting,
because $n=p$ is the only coincidence, and at least three after
the generic lift. Thus the projected rank can vary only when $|J|=3$,
and is then at least two.
In this case $\widehat{L}_{ij}+\widehat{R}_k$ has dimension eleven,
so the sum of all assigned subspaces has dimension at least thirteen.
A subset with this sum of prescribed subspaces contains at most
three columns assigned to $\widehat{L}_{ij}$, three to $\widehat{R}_k$,
three $d_\ell$ (as $k\notin J'$), and three $c_e$.
Its size is at most twelve, so the independence inequality holds
regardless of the projected rank. All other inequalities have
unchanged dimensions. The criterion therefore proves both that
$\tau$ is an automorphism and that the same labeled $B_{40}$ is
obtained from every choice of realization and infinite field.

The sixteen columns in $Y$ are uniform of rank seven by the same
criterion. If a subset uses generic columns from just one
$\widehat{R}_i$ and only $d_j$ with $j\ne i$, its assigned spaces
lie in a six-dimensional space and it has at most six columns.
Adding $d_i$ or a generic column from another $\widehat{R}_j$ makes
the assigned spaces span $\widehat{Y}$. Subsets of the $d_j$ alone
are independent. Thus every set of at most seven columns is independent.

Consider a partition of $E(B_{40})$ into parts $Q_1,Q_2$ of size
at least two. One part, say $Q_1$, spans $\widehat{Y}$ because one
part contains at least eight of its sixteen columns.
If $Q_1$ also spans $\widehat{X}$, then $r(Q_1)=14$ and
$r(Q_2)\ge2$ by simplicity.
If $Q_2$ spans $\widehat{X}$, then $r(Q_1)\ge7$ and $r(Q_2)\ge8$.
Any one of the $c_e$ lies outside both subspaces and increases the
corresponding bound for the part containing it, so their ranks sum
to at least sixteen.
In the remaining case neither part spans $\widehat{X}$. Uniformity
forces its fourteen columns to split into two sets of size seven.
Each has rank seven. Since $\widehat{X}\cap\widehat{Y}=H$ has dimension
one, $r(Q_1)\ge7+7-1=13$, while $r(Q_2)\ge7$.
The rank sum is again at least sixteen. This proves $3$-connectivity.

For $P\in\ten(T,B_{40})$, put $C=x_X\cup y_Y\cup z_A$.
The designated columns still span $\widehat{L}_i,\widehat{R}_i$, so
\cref{lem:fourcells} applies and $P/C$ has basis
$z_{d_1},\ldots,z_{d_4}$.
Because $d_i\in Y$, the element $y_{d_i}$ is contracted.
The column triangle makes $x_{d_i}$ parallel to $z_{d_i}$,
so the four $x_{d_i}$ also form a basis.
The $x$-row contracted by $x_X$ has the relations of $u_e,s_i$
on $x_{c_e},x_{d_i}$; the $y$-row contracted by $y_Y$ has those
of $v_e$ on $y_{c_e}$. Further contraction preserves these closure
relations. Since $z_{c_e}\in C$, the elements $x_{c_e},y_{c_e}$
span each other in $P/C$. The $x_{c_e}$ therefore satisfy both
lifted systems of relations. They span $P/C$, because the $u_e$
span all the $s_i$ and hence the four basis elements $x_{d_i}$.

In $P/x_X$, the four $x_{d_i}$ together with $x_{c_e}$ for
$e\in F^+$ have rank four, since $U_{F^+}\subseteq S$.
They retain rank four in $P/C$.
The closure-preservation observation in \cref{sec:basics} shows
that their entire restriction is unchanged. In particular,
$x_{c_*}$ is a nonloop.
Define $D_P$ by contracting $C\cup\{x_{c_*}\}$, restricting to
$\{x_{c_e}:e\in I\}$, and relabeling $x_{c_e}$ as $e$.
The preceding spanning statement gives $r(D_P)=3$.
Contracting $*$ in either lifted source recovers $A_1,A_2$, so
\begin{equation}\label{eq:closure}
 \cl_{A_1}(J)\cup\cl_{A_2}(J)\subseteq\cl_{D_P}(J)
 \quad(J\subseteq I),\qquad D_P|F=A_1|F.
\end{equation}
The equality on $F$ follows by contracting $x_{c_*}$ in the unchanged
restriction just identified.
The contracted set has constant rank $2N-3$, so the map
$P\mapsto D_P$ preserves the weak order.
The closure inclusions give the three spanning relations in
\cref{lem:test}. Every original basis of $C_0$ still spans all of
$I$ by the sequence of closures above. Hence $C_0$ retains rank
three, and its closure relations also persist. The same observation
in \cref{sec:basics} gives the prescribed restriction on $C_0$.

Write $\tau P$ for the product obtained by relabeling its second
factor by $\tau$, and $\pi D_P$ for the relabeling of $D_P$ by $\pi$.
The permutation $\tau$ fixes every label in $X,Y$ and fixes $c_*$.
It permutes $A$, so it preserves the contracted set and gives
$D_{\tau P}=\pi D_P$.
Since $\pi$ fixes $p$ and exchanges $m,n$, it exchanges the two
entries of \eqref{eq:pair}. For an induced product, this relabeling
amounts to permuting the columns representing $B_{40}$ by $\tau$
while keeping the representation of $T$ fixed. The two products
therefore attain distinct rank pairs and lie in distinct components
of $\ten(T,B_{40})$ by \cref{lem:test}.
\end{proof}

\begin{corollary}\statementanchor\label[corollary]{cor:partner}%
Let $A$ be a matroid and let $B_{40}$ be as in \cref{prop:forty}.
If $\si(A)$ is free, then $\ten(A,B_{40})$ is a singleton.
Otherwise, $\ten(A,B_{40})$ is either empty or has a positive even
number of connected components. In particular, $\ten(A,B_{40})$
has a greatest element if and only if $\si(A)$ is free.
\end{corollary}
\begin{proof}
Equation \eqref{eq:rect} makes a loop of $A$ give a row of loops,
and makes corresponding entries of parallel rows parallel.
Deleting these prescribed loops and parallel copies, and adding
them back, are inverse order-preserving operations on the product
posets for $A$ and $\si(A)$. We may therefore assume $A$ is simple.
If $A$ is free, the direct sum of the rows is a tensor product.
It is unique because the row ranks sum to the total rank, forcing
the rows to be direct summands.

Suppose $A$ is not free and $\ten(A,B_{40})$ is nonempty.
Fix a circuit $C$ of $A$. Since $A$ is simple, we can choose a
three-element subset $X\subseteq C$. Identify $(A/(C-X))|X$ with
the triangle $T$. For each $P\in\ten(A,B_{40})$, the tensor-product
minor property \cite[Proposition~2.7]{Anderson} gives
\[
 Q(P)=\bigl(P/((C-X)\times E(B_{40}))\bigr)|_{X\times E(B_{40})}
 \in\ten(T,B_{40}).
\]
Since $C-X$ is independent, \eqref{eq:rect} gives
$r_P((C-X)\times E(B_{40}))=14(|C|-3)$ for every $P$.
Thus $P\mapsto Q(P)$ preserves the weak order. By \cref{prop:forty}
and \cref{lem:test}, the pair $\sigma(D_{Q(P)})$ is constant on
each component of $\ten(A,B_{40})$.

Relabeling the second factor by $\tau$ is an order automorphism of
both product posets. Since we contract and retain whole rows,
$Q(\tau P)=\tau Q(P)$. By \cref{prop:forty}, $\tau$ interchanges
the two unequal entries of $\sigma(D_{Q(P)})$. Hence $P$ and
$\tau P$ lie in distinct components. As $\tau^2$ is the identity,
the components occur in pairs.
\end{proof}

After adding one point to $B_{40}$, we can use the contraction
from the proof of \cref{prop:forty} in a symmetric square.

\begin{lemma}\statementanchor\label[lemma]{lem:both}%
The matroid $B_{40}$ has a simple rank-$14$ extension $B_{40}^+$ on
$41$ points. Over every infinite field, the two representations in
\cref{prop:forty} extend to representations of $B_{40}^+$ whose
symmetric squares lie in distinct components of $\Sp_2(B_{40}^+)$.
\end{lemma}
\begin{proof}
Choose labels $x\in Y$ and $y\in X$ among the generic columns of
$B_{40}$. Both are fixed by $\tau$.
Add a point $z$ in the two-dimensional span of their columns,
outside every span of old columns that does not contain that entire
subspace. Each excluded span meets the projective line in at most
one point, so such a choice exists over every infinite field.
For an old set $J$, the new point lies in its span precisely when
$\{x,y\}\subseteq\cl_{B_{40}}(J)$.
Thus the extension depends only on the labeled matroid and $x,y$;
it is the same for both representations, and $\tau$ extends to it
by fixing $z$. The excluded spans include all old one-point spans,
so the extension is simple and has the same rank.

Let $P\in\Sp_2(B_{40}^+)$ and put $E=E(B_{40})$.
In this proof write $x_a=xa$ and $x_U=\{xa:a\in U\}$ for
$U\subseteq E$, and similarly for $y,z$.
Set $R=P|(x_E\cup y_E\cup z_E)$ and $N=14$.
The symmetric-power axioms make each row a copy of $B_{40}$ and
each column a triangle.
Choose a basis $B$ of $B_{40}$ containing $x,y$.
The $2N-1$ distinct monomials in $xB\cup yB$ are independent by
\cref{lem:symres}, because they are contained in $\Sy^2B$.
They span $x_E\cup y_E$, and the column triangles then span $z_E$.
Consequently $r(R)=2N-1$.

Put $C=x_X\cup y_Y\cup z_A$.
Since $z\notin E$, the only element common to two rows is
$x_y=y_x=xy$. It belongs to $C$ because $y\in X$ and $x\in Y$.
The spanning argument of \cref{lem:fourcells}, which uses only the
row restrictions and column triangles, shows that the four
$z_{d_i}$ span $R/C$.
Fix $i$ and put $D_i=L_i\cup R_i$.
Since $\widehat{X}+\widehat{R}_i$ and $\widehat{Y}+\widehat{L}_i$ are
hyperplanes, the sets $x_{X\cup D_i}$ and $y_{Y\cup D_i}$ each
have rank $N-1$. They share the nonloop $xy$, as $y\in X$ and
$x\in Y$, so their union has rank at most $2N-3$.
It spans $z_{D_i}$ by the column triangles. Since $D_i$ has corank
one in $Z_i$, one further element of the $z$-row suffices to span
$z_{Z_i}$. The resulting set spans $C$ and the other three
$z_{d_j}$ and has rank at most $2N-2<r(R)$.
Thus each $z_{d_i}$ is indispensable, and the four form a basis of
$R/C$. In particular, $r_R(C)=2N-5$.

The remainder of the contraction argument in \cref{prop:forty}
uses only these four basis elements, the row restrictions, and the
column triangles. It therefore applies to $R$: the element
$x_{c_*}$ is a nonloop of $R/C$, and contracting it and retaining
the $x_{c_e}$ for $e\in I$ gives a rank-three minor satisfying
\eqref{eq:closure}. The restrictions on $C_0,C_1$ are preserved
by the same closure and rank arguments.
The total contracted rank is the constant $2N-4$, so this minor map
preserves the weak order. \Cref{lem:test} gives a rank pair
constant on each component of $\Sp_2(B_{40}^+)$.

Extend one representation of $B_{40}$ by the chosen $z$ and relabel
by $\tau$ to obtain an extension of the other.
On degree-two monomials, $\tau$ preserves each row and $C$, fixes
$x_{c_*}$, and sends $x_{c_e}$ to $x_{c_{\pi(e)}}$.
The induced permutation on the nine retained labels fixes $p$
and exchanges $m,n$. The resulting symmetric squares have opposite
rank pairs and hence lie in distinct components.
\end{proof}
\section{Exterior powers}\label{sec:ext}

For each integer $q\ge1$, we construct a simple $3$-connected rank-four
matroid $H_q$ for which $\Ex_2(H_q)$ has at least $2^q$ components.
Every exterior square of $H_q$ has $q$ fixed minors satisfying the
hypotheses of \cref{lem:test}. We first describe the contraction
used to obtain these minors.

Take an ordered basis $1,2,3,4$ of a simple rank-four matroid $M$.
For $P\in\Ex_2(M)$ put
\[
       W=\{12,23,34\},\qquad D=P/W.
\]
By \cref{lem:extbasis}, $D$ has basis $13,14,24$, and
$r_D(S)=r_P(S\cup W)-3$ for $S$ disjoint from $W$.
Consequently $P\mapsto D$ preserves the weak order.
As in \cref{sec:basics}, $ab$ denotes the line of $M$ spanned by $a,b$,
regarded as an element of $P$. Write $g\sim h$ when the labels $g,h$
are nonloops and parallel in $D$.
Call an element $v$ of $M$ ordinary if it lies outside both
$\cl_M(123)$ and $\cl_M(234)$, where strings inside $\cl_M$ denote sets.
The star of $v$ is the set of line labels containing $v$.

\begin{lemma}\statementanchor\label[lemma]{lem:star}%
For each ordinary $v$, the restriction of $D$ to the star of $v$
is $\si(M/v)$ under the natural identification.
Moreover $v2\sim24$ and $v3\sim13$.
\end{lemma}

\begin{proof}
In the star of $2$ in $P$, the set $\{12,23,v2\}$ is a basis by E1,
as is $\{12,23,24\}$. Hence $v2$ and $24$ are parallel after
contracting $12,23$. Since $24$ survives contraction of $W$,
$v2\sim24$ in $D$. Similarly, $v3\sim13$. The basis $1,2,3,v$ of $M$ gives six
independent labels in $P$. Five of them, $12,13,23,v2,v3$, lie in
$\cl_P(W\cup\{13,24\})$, a flat of rank five. Hence $v1$ lies outside
that flat. Thus $v1,v2,v3$ are independent in $D$, and the star
of $v$ retains rank three. Its spanning relations persist under
contraction, so the observation in \cref{sec:basics} shows that its
restriction remains $\si(M/v)$, as given by E1.
\end{proof}

Suppose now that $M$ is represented over a field $K$.
Take the basis columns to be the standard unit vectors $e_1,\ldots,e_4$.
Each ordinary column can be scaled to
$u=(1,A_u,B_u,t_u)^{\mathsf T}$ with $t_u\ne0$. For fixed $u$,
the surviving coordinates of $u\wedge w$ after contracting $W$, in the
order $13,24,14$, are
\[
 \rho_u(w)=(w_3-B_u w_1,\ A_u w_4-t_u w_2,\ w_4-t_u w_1).
\]
Since $\ker\rho_u=\spn{u}$, the same map gives coordinates on
$K^4/\spn{u}$. For an ordinary $v$ with $t_v\ne t_u$, dividing
$\rho_u(v)$ by its last coordinate gives the affine point
\begin{equation}\label{eq:coords}
 z_{uv}=(x_{uv},y_{uv})=
 \left(\frac{B_v-B_u}{t_v-t_u},\,
       \frac{A_u t_v-A_v t_u}{t_v-t_u}\right).
\end{equation}
In the induced exterior square, two such line labels are parallel
after contraction exactly when their affine coordinates agree.

To force selected equalities in every abstract exterior square, include
columns
\[
       X_x=(0,0,x,1)^{\mathsf T},\qquad
       Y_y=(1,y,0,0)^{\mathsf T}
\]
on the two lines $34$ and $12$, respectively. We call them markers and
allow $X_0=4$, $Y_0=1$. We mark a pair $(x,y)$ by including both markers.
In the quotient by $u$, the images of $X_a$ and $Y_b$ have affine
coordinates $(a,A_u)$ and $(B_u/t_u,b)$, respectively. The images of
$2$ and $3$ are the points at infinity in the vertical and horizontal
directions, respectively.

\begin{lemma}\statementanchor\label[lemma]{lem:markers}%
Suppose $u,v$ are ordinary, $t_u\ne t_v$ and $z_{uv}=(x,y)$ is marked.
In every $P\in\Ex_2(M)$, the label $uv$ is a nonloop of $D=P/W$,
and its parallel class is determined by the two markers.
In particular, line labels associated with the same marked pair are
parallel in $D$.
\end{lemma}

\begin{proof}
For $F\in\{2X_x,3Y_y,23\}$, the set $\mathcal N_F$ is a flat of $P$
by E2 and contains $W$, so $\mathcal N_F-W$ is a flat of $D$.
In the quotient by $u$, the
point $(x,y)$ lies on the vertical line through the image of $X_x$
and on the horizontal line through the image of $Y_y$, but off the
line at infinity. Thus in $M$ the sets $\{u,v,2,X_x\}$ and
$\{u,v,3,Y_y\}$ have rank less than four, whereas $\{u,v,2,3\}$
is a basis. Hence $uv$ belongs to the first two flats but not to the
third, so it is a nonloop.
The first flat contains $24$ but misses $13$, and the second contains
$13$ but misses $24$. They are distinct proper flats of the rank-three
matroid $D$, so their intersection has rank at most one. All occurrences
of the marked pair therefore give the same point.
\end{proof}

We now construct rank-four configurations over an arbitrary infinite
field $K$. Fix a finite forest whose edges are labeled by affine points,
with distinct first coordinates and distinct second coordinates at
each vertex, and specify which affine points are marked.
An edge belongs to the stars at both endpoints, so its label is
shared by those two restrictions.
Include the four basis vectors and the two markers for each marked point,
with one column per distinct marker, counting $X_0=4$ and $Y_0=1$
only once. Use one ordinary column for each vertex. Root each tree.
Choose all $t_v$ and, for each root $v$, the coordinates $A_v,B_v$
independently and generically. For a child $v$ of $u$ with edge label $(x,y)$, put
\begin{equation}\label{eq:leaf}
  A_v=y+(A_u-y)t_v/t_u,\qquad B_v=B_u+x(t_v-t_u).
\end{equation}
Then $\rho_u(v)=(t_v-t_u)(x,y,1)$, so $z_{uv}=(x,y)$.
The recurrence is reversible, so rerooting gives an invertible change
of parameters.

\begin{lemma}\statementanchor\label[lemma]{lem:groups}%
With the marker labels and the identifications $X_0=4$, $Y_0=1$ fixed,
the resulting simple rank-four matroid is determined by the forest,
the collinear triples of edge labels incident with each vertex, and
the equalities between edge coordinates and marker coordinates,
including zero.
\end{lemma}
\begin{proof}
Work over the rational function field in the chosen parameters.
The distinct $t_v$ and the forms of the marker columns give simplicity;
the four basis columns give rank four. We determine the bases.
To test a determinant identity, we may equate adjacent vertex parameters:
the only denominators in \eqref{eq:leaf} are products of nonzero
vertex parameters.
Three vertices of one tree have noncollinear projections in both
$(t,B)$ and $(t,A)$. Root at the common vertex of the three pairwise
paths. Setting a child's parameter equal to its parent's collapses
their edge. Collapse all but the first edge on each branch to a
selected vertex. If the root was not selected, collapse one more
branch to the root. The two remaining edges have distinct slopes $x$
in the first projection and distinct intercepts $y$ in the second.
For nonadjacent vertices $u,v$ of the same tree, neither coordinate
of $z_{uv}$ is constant.
Indeed, orient the path from $u$ to $v$, and write $(x_{ij},y_{ij})$
for the label of each oriented edge $ij$ on this path.
Summing \eqref{eq:leaf} over these edges gives
\[
 B_v-B_u=\sum_{ij}x_{ij}(t_j-t_i),\qquad
 A_v/t_v-A_u/t_u=\sum_{ij}y_{ij}(1/t_j-1/t_i),
\]
and each interior parameter has a nonzero coefficient in the first
sum and its reciprocal has a nonzero coefficient in the second.

Since $t_u\ne t_v$ for distinct vertices $u,v$ of one tree, their
span is the graph of a linear map from coordinates $1,4$ to $2,3$.
By \eqref{eq:coords}, its matrix $G_{uv}$ satisfies
\[
 \binom{A_w}{B_w}=G_{uv}\binom{1}{t_w}\quad(w=u,v),\qquad
 G_{uv}=\begin{pmatrix}y_{uv}&a\\ b&x_{uv}\end{pmatrix}.
\]
Two such spans are complementary exactly when the difference of
their matrices is nonsingular.
On a path $v_0,\ldots,v_\ell$ of length $\ell\ge3$, write
$t_j=t_{v_j}$ and $G_j=G_{v_{j-1}v_j}=
\left(\begin{smallmatrix}y_j&a_j\\ b_j&x_j\end{smallmatrix}\right)$.
Since $G_j$ and $G_{j+1}$ agree on $(1,t_j)^{\mathsf T}$, we have
\[
 a_j-a_{j+1}=\frac{y_{j+1}-y_j}{t_j},\qquad
 b_j-b_{j+1}=(x_{j+1}-x_j)t_j.
\]
Summing over $j$, we see that the term $t_{\ell-1}/t_1$ in
$\det(G_1-G_\ell)$ can only come from
$-(a_1-a_2)(b_{\ell-1}-b_\ell)$. Its coefficient is
$-(y_2-y_1)(x_\ell-x_{\ell-1})\ne0$ since adjacent edge labels
differ in both coordinates. Thus the first two and last two vertices
of the path are independent.

Suppose four selected vertices of a tree are coplanar. Every three
are independent by the projection argument above, so they determine
a plane. Let $a$ be an endpoint of a longest path in their minimal
connecting subtree, and let $b$ be its neighbor on that path.
The endpoint $a$ is selected. If $b$ is not selected, root the tree at
$b$. The other three selected columns are independent of $t_a$.
Since the determinant vanishes identically, substituting $t_a=t_b$
shows that $b$ lies in their plane: this substitution replaces the
column at $a$ by the column at $b$ and leaves the other three unchanged.
Thus the neighbors of both endpoints lie in the same plane.
If the path had length at least three, its first two and last two
vertices would contradict the independence just proved.
The selected vertices therefore lie in one star, possibly including
its center. Projection from the center shows that they are coplanar
exactly when the corresponding incident edge labels are collinear.
When all four are neighbors, the same endpoint argument first places
the center in their plane. This condition is determined by the
collinear triples of incident edge labels.

A tree contributing just one vertex supplies a generic column by
rerooting, so it suffices in this case to test the remaining triple.
For a pair $u,v$ in one tree, the entries $a,b$ of $G_{uv}$ vary
freely since the changes $A_w\mapsto A_w+\eta t_w$ and
$B_w\mapsto B_w+\xi$ throughout that tree preserve \eqref{eq:leaf}.
For two pairs from different trees, applying these changes to the
first tree gives a nonzero $\eta\xi$ term in the determinant of the
difference of their matrices. Thus the two spans are complementary.

For two vertices $u,v$ in one tree, quotienting by their span sends
columns $2,3$ to the standard basis and sends $X_c,Y_e$ to
$(-a,c-x_{uv})$ and $(e-y_{uv},-b)$. Since $a,b$ vary independently,
the only pairs of columns on $12\cup34$ that can be dependent in this quotient
are $\{2,X_c\}$ with $c=x_{uv}$ and $\{3,Y_e\}$ with $e=y_{uv}$.
By the nonconstancy of \eqref{eq:coords} for nonadjacent vertices,
these equalities occur generically only on an edge, where they are
among the prescribed coordinate equalities.
Three vertices in one tree are independent with $2$ or $3$ by the
projection argument. They are also independent with $X_c$ or $Y_e$:
the inverse coordinate changes send these markers to $X_c-\eta e_2$
and $Y_e-\xi e_3$, respectively, so the corresponding determinants
have a nonzero coefficient of $\eta$ or $\xi$.
It remains to classify the dependent triples.
A triple with just one vertex from some tree is independent by
rerooting there. For two vertices of one tree, no column on
$12\cup34$ vanishes modulo their span. Three vertices of one tree
are independent by either projection. Since $12$ and $34$ are
complementary, a triple is dependent exactly when it lies on one
of these two marker lines. Four columns on $12\cup34$ form a basis exactly
when two lie on each line. Together with the preceding cases, this
determines every basis from the stated data.
The classification is valid over every field realizing those data.
Over the given infinite field, generic specialization preserves all
nonzero minors and keeps every $t_v$ and every difference $t_v-t_u$
with $u\ne v$ nonzero. It therefore yields the same labeled matroid.
\end{proof}

We apply the construction to $q$ copies of the restrictions in
\eqref{eq:pieces}.

\begin{lemma}\statementanchor\label[lemma]{lem:trees}%
For every integer $q\ge1$, there is a simple $3$-connected rank-four
matroid $H_q$ on $15q+12$ points with $2^q$ representations over every
infinite field whose induced exterior squares lie in distinct
components of $\Ex_2(H_q)$.
\end{lemma}
\begin{proof}
Take vertices $w_0,\ldots,w_4$ for the sets in \eqref{eq:pieces}.
Label $w_0w_2,w_2w_1,w_1w_3,w_1w_4$ by $p,f,m,n$, respectively.
At $w_i$ add a pendant edge for each remaining label of $C_i$.
This gives a tree with five internal vertices and ten leaves.
Mark $\ell_1,\ell_2,r_1,r_2,h$.
Fix an infinite field $K$. In each of $q$ copies choose one of the
two realizations of \cref{lem:test}, independently of the other copies.
Use common coordinates for $\ell_1,\ell_2,r_1,r_2,p$, and choose
$f,h$ and whichever of $m,n$ differs from $p$ to be distinct from all
other points apart from these prescribed coincidences.
Since $K$ is infinite, we can choose a line at infinity missing all
these points and two distinct directions on it avoiding the finitely
many directions determined by pairs of points. Taking $\ell_1$ as
the origin and the axes in these directions makes distinct points
differ in both coordinates across all copies.

For each consecutive pair of copies, replace the two pendant edges
labeled $\ell_1$ at $w_3$ of the first and $w_0$ of the second by a
single edge joining these vertices, deleting the two leaves. This preserves every
list of incident labels. The tree has $15q-2(q-1)=13q+2$ vertices.
The four common marked labels and the $q$ labels $h$ contribute
$2(q+4)$ markers including $1,4$. With $2,3$ this gives $15q+12$ points.
In each copy, the restriction on $C_i$ fixes the collinear triples
of incident labels at $w_i$. Within a copy, only $p$ and one of $m,n$
represent the same point, and all three labels are unmarked.
Thus an edge shares a coordinate with a marked point
exactly when it bears that point's label. By \cref{lem:groups}, the
labeled matroid $H_q$ is independent of the realizations and of $K$.

Distinct edges determine distinct lines of $H_q$, since no three
tree vertices are collinear by the proof of \cref{lem:groups}.
By \eqref{eq:coords} and \eqref{eq:leaf}, the image of each neighbor
$v$ of $w_i$ in $K^4/\spn{w_i}$ has projective coordinates $[x:y:1]$
under $\rho_{w_i}$, where $(x,y)$ labels the edge $w_iv$. Thus the
neighbors of $w_i$ realize $C_i$ in $H_q/w_i$. By \cref{lem:star}, for every
$P\in\Ex_2(H_q)$ the corresponding line labels in $P/W$ have the
prescribed restriction on $C_i$.

Each internal edge gives the same line label at both endpoints.
Within each copy, only marked labels occur on more than one edge.
By \cref{lem:markers}, the line labels of all edges bearing a given
marked label are parallel in $P/W$.
In each copy fix one edge for each of the nine labels. Replacing
parallel elements by these representatives preserves all five
restrictions. Since $W$ always has rank three, each of the $q$
resulting minor maps preserves the weak order. By \cref{lem:test},
the list of $q$ rank pairs is constant on each component. In the
induced exterior squares, \eqref{eq:coords} recovers the chosen
affine points, so the $2^q$ choices give distinct lists and hence
distinct components.

Finally, suppose the matroid were not $3$-connected. A separating
partition with both parts of size at least two would have each part
of rank at least two and their rank sum at most five. The configuration
would therefore be covered by a line and a plane.
The plane cannot contain both marker lines
$12$ and $34$, since together they have rank four. It therefore meets
one of them in at most one point. As that line contains at least three
points, the covering line contains at least two of them and hence
coincides with it. Every tree vertex has nonzero first and last
coordinates, so it lies on neither marker line. All tree vertices
would therefore lie in the plane, contrary to the independence of
the four vertices on the path $w_0,w_2,w_1,w_3$ proved in
\cref{lem:groups}.
\end{proof}

\section{Proof of the main theorem}\label{sec:many}

We combine the constructions from \cref{sec:tensor,sec:ext} by taking
a direct sum and then truncating its rank. The following lemma gives
a representation of the resulting matroid over any infinite field.

\begin{lemma}\statementanchor\label[lemma]{lem:union}%
Let $r\ge1$ be an integer, and let $M_1,\ldots,M_l$ be matroids of
rank at most $r$ on pairwise disjoint sets $E_1,\ldots,E_l$.
Fix representations over an infinite field $K$, with column spans
$V_1,\ldots,V_l$. For independently and generically chosen linear
embeddings $V_i\to K^r$, the images of all columns represent a matroid
whose rank on every $X\subseteq\bigcup_{i=1}^l E_i$ is
\[
 \min\left\{r,\sum_{i=1}^l r_{M_i}(X\cap E_i)\right\}.
\]
\end{lemma}
\begin{proof}
The displayed quantity is an upper bound for every choice of the
embeddings. Fix $X$ and, for each $i$, choose a basis of the columns
indexed by $X\cap E_i$. List these bases consecutively, and send their
vectors successively to the standard basis vectors
$e_1,\ldots,e_r,e_1,\ldots$ of $K^r$.
Each individual list has length at most $r$, so its images are
independent and its assignment extends to a linear embedding of $V_i$.
The images of the selected columns attain the stated rank bound.
Thus, for each $X$ with positive rank bound, some minor of that order
is a nonzero polynomial in the entries of the linear maps.
Injectivity of each map can also be ensured by requiring one maximal
minor to be nonzero. Since $K$ is infinite, these finitely many nonzero
polynomials are simultaneously nonzero for some choice of the maps.
Consequently generic embeddings attain all the rank bounds simultaneously.
\end{proof}

The following proposition strengthens \cref{thm:mason}.

\begin{proposition}\statementanchor\label[proposition]{prop:many}%
For integers $r\ge14$, $q\ge1$ and $n\ge56q+r-2$, there exists a simple
$3$-connected matroid $M$ of rank $r$ on $n$ points such that each
of the posets
\[
 \Sp_d(M)\quad(d\ge2),\qquad
 \Ex_k(M)\quad(2\le k\le r-2),\qquad
 \ten(U_{2,3},M)
\]
has at least $2^q$ components. Over every infinite field $K$, one can
choose $2^q$ representations of $M$ that induce matroids in pairwise
distinct components of each of these posets, using one fixed
representation of $U_{2,3}$ for all tensor products over $K$.
\end{proposition}
\begin{proof}
Put $a=n-56q-12$, so $a\ge r-14\ge0$.
Let $B_1^+,\ldots,B_q^+$ be pairwise disjoint labeled copies of
$B_{40}^+$ from \cref{lem:both}. Let $N$ be their direct sum with a
copy of $H_q$ from \cref{lem:trees} and $a$ one-element matroids of
rank one, all on disjoint ground sets. Then
\[
 |E(N)|=41q+(15q+12)+a=n,\qquad
 r(N)=14q+4+a\ge r+4.
\]
Let $M$ be the rank-$r$ truncation of $N$; that is,
$r_M(X)=\min\{r,r_N(X)\}$ for every $X\subseteq E(N)$.
The matroid $M$ has rank $r$ and is simple, because $N$ is simple
and $r\ge2$. Each summand of $N$ has rank at most $r$, so truncation
preserves its restriction.

To prove $3$-connectivity, consider a partition $E(M)=X\sqcup Y$
with $|X|,|Y|\ge2$. If one part spans $M$, simplicity gives
$r_M(X)+r_M(Y)\ge r+2$. Otherwise truncation changes neither rank,
and submodularity gives
\[
 r_M(X)+r_M(Y)=r_N(X)+r_N(Y)\ge r(N)\ge r+4.
\]
Thus $M$ is $3$-connected.

Fix an infinite field $K$. Index both the realizations in
\cref{lem:test} and the representations in \cref{lem:both} by $0,1$.
For each word $s=(s_1,\ldots,s_q)\in\{0,1\}^q$, use realization $s_i$
in copy $i$ of the construction of $H_q$ and representation $s_i$
for $B_i^+$. Apply \cref{lem:union} to these representations and
those of the one-element summands to obtain a representation of
$M$ in $K^r$. The rank formula shows that the labeled matroid $M$ is independent
of the word and the field. Fix one representation of $T=U_{2,3}$
over $K$ for all the tensor products.

Let $s,t$ be distinct words, and choose $i$ with $s_i\ne t_i$.
Restricting a tensor product to $T$ times the $40$-element restriction
of $B_i^+$ gives an order-preserving map to $\ten(T,B_{40})$.
The products induced by the representations indexed by $s,t$ have
images in distinct components by \cref{prop:forty}.
For $d\ge2$, fix $w\in\Sy^{d-2}E(M)$, restrict to
$w\Sy^2 E(B_i^+)$, and cancel $w$.
By \cref{lem:symres}, this gives an order-preserving map
$\Sp_d(M)\to\Sp_2(B_i^+)$, and the two induced powers have images
in distinct components by \cref{lem:both}.

For $2\le k\le r-2$, apply \cref{lem:slice} to $U=E(H_q)$.
Since $r_M(U)=4$ and $k-2\le r-4$, it gives an order-preserving map
$\Ex_k(M)\to\Ex_2(H_q)$ that sends induced powers to those of the
restricted representations. The images indexed by $s,t$ lie in
distinct components by \cref{lem:trees}.
An order-preserving map sends each component into a single component.
Thus the $2^q$ representations give members in pairwise distinct
components of every stated poset.
\end{proof}

\begin{proof}[Proof of \cref{thm:mason}]
Apply \cref{prop:many} with $q=1$ and $n=r+54$. Over each infinite
field, the same two representations of $M$ induce members in distinct
components of every listed poset, with the representation of $U_{2,3}$
fixed for both tensor products. Thus each poset is nonempty and has
no greatest element.
\end{proof}

\subsection*{Declaration of generative AI use}
\noindent During the preparation of this manuscript, the authors used
ChatGPT and OpenAI's Codex to assist with proofs, computational checks,
literature searches, and language editing. The authors take full
responsibility for the manuscript.

\medskip
\noindent\begin{minipage}{\linewidth}
\small
\textsc{School of Mathematics, Hunan University}, Changsha 410082, Hunan, China\par
\href{mailto:zihaoh@hnu.edu.cn}{\texttt{zihaoh@hnu.edu.cn}}\quad
\href{mailto:miaowangmath@hnu.edu.cn}{\texttt{miaowangmath@hnu.edu.cn}}\quad
\href{mailto:wangsuijie@hnu.edu.cn}{\texttt{wangsuijie@hnu.edu.cn}}
\end{minipage}
\end{document}